\documentclass[11pt]{amsart}

\usepackage{amsmath, amsthm, amscd, amsfonts, amssymb, enumerate,verbatim, newlfont, calc, graphicx, color}
\usepackage[bookmarksnumbered, colorlinks, plainpages]{hyperref}
\usepackage{tikz} 
\usepackage{doi}
\usepackage{cancel}
\newtheorem{theorem}{Theorem}[section]

\newtheorem{lemma}[theorem]{Lemma}
\newtheorem{proposition}[theorem]{Proposition}

\newtheorem{corollary}[theorem]{Corollary}

\usepackage{longtable}

\usepackage{microtype}
\usepackage{enumitem}
\setlist[enumerate]{leftmargin=*,itemsep=2pt,topsep=4pt}

\newcommand{\Ass}{\operatorname{Ass}}
\newcommand{\supp}{\operatorname{supp}}
\newcommand{\conv}{\operatorname{conv}}
\newcommand{\NN}{\mathbb{N}}
\newcommand{\RR}{\mathbb{R}}
\newcommand{\mm}{\mathfrak{m}}
\newcommand{\pp}{\mathfrak{p}}
\newcommand{\one}{\mathbf{1}}
\newcommand{\ic}[1]{\overline{#1}}
\newcommand{\FF}{\mathcal{F}}
\newcommand{\wt}{\operatorname{wt}}

\begin{document}

\author[M. Cimpoea\c{s}, M. Nasernejad,  A. A. Qureshi, and J. T. Toledo]{Mircea Cimpoea\c{s}$^{1,2}$, Mehrdad Nasernejad$^{3,4,*}$, 
Ayesha Asloob Qureshi$^{5}$ and    Jonathan T. Toledo$^{6}$}

\title[Persistence of square-free monomial ideals in six variables]{Persistence of square-free monomial ideals in six variables}
  \subjclass[2010]{13A30, 13F20, 13E05, 05C70, 90C27}
\keywords{Square-free monomial ideals, persistence property, associated primes, integral closure, normal monomial ideals}

\thanks{$^*$Corresponding author}

\thanks{E-mail addresses:  mircea.cimpoeas@imar.ro, m\_{n}asernejad@yahoo.com,
  aqureshi@sabanciuniv.edu, and  jonathan.toledo@infotec.mx}  
\maketitle

\begin{center}
{\it
$^{1}$National University of Science and Technology Politehnica Bucharest,\\
Faculty of Applied Sciences, Bucharest 060042, Romania\\
$^{2}$
Simion Stoilow Institute of Mathematics, Research Unit 5, P.O. Box 1-764, Bucharest 014700, Romania\\
$^{3}$Univ. Artois, UR 2462, Laboratoire de Math\'{e}matique de  Lens (LML),   F-62300 Lens, France \\ 
$^{4}$Universit\'e  Caen Normandie, ENSICAEN, CNRS, Normandie Univ, GREYC UMR  6072, F-14000 Caen,  France\\
$^{5}$Sabanc\i\;University, Faculty of Engineering and Natural Sciences, \\
Orta Mahalle, Tuzla 34956, Istanbul, Turkey \\
$^{6}$INFOTEC Centro de investigaci\'{o}n e innovaci\'{o}n en informaci\'{o}n  y comunicaci\'{o}n, Ciudad de M\'{e}xico,14050, M\'{e}xico
}
\end{center}

\vspace{0.4cm}

\begin{abstract}
In this paper, we prove that every square-free monomial ideal in six variables satisfies the persistence property. In particular, our result gives an affirmative answer to an open question posed in~\cite{CNQ_1}.
\end{abstract}

\vspace{0.4cm}


\section{Introduction}

Let $I$ be an ideal of a commutative Noetherian ring $R$. A prime ideal $\mathfrak p$ of $R$ is called an
\emph{associated prime} of $R/I$ if there exists an element $f\in R$ such that $\mathfrak p=(I:_R f)=\{r\in R\mid rf\in I\}.$
The set of all associated primes of $R/I$ is denoted by $\Ass_R(R/I)$. In 1979, Brodmann \cite{BR} proved that
the sequence $\big\{\Ass_R(R/I^s)\big\}_{s\geq 1}$ is eventually stationary. More precisely, there exists a
positive integer $s_0$ such that $\Ass_R(R/I^s)=\Ass_R(R/I^{s_0})$  for all $s\geq s_0.$ 
Motivated by this result, one may ask whether the associated prime ideals of successive powers of $I$ satisfy a
monotonicity property. We say that $I$ has the \emph{persistence property} if $\Ass_R(R/I^k)\subseteq \Ass_R(R/I^{k+1})$ 
for  all $k\geq 1.$

Suppose now that $I$ is a monomial ideal in the polynomial ring $R=K[x_1,\ldots,x_n]$ over a field $K$, where
$x_1,\ldots,x_n$ are indeterminates, and let $\mathfrak m=(x_1,\ldots,x_n)$ denote the homogeneous
maximal ideal of $R$. Combinatorial methods have played an important role in identifying classes of monomial ideals
that satisfy the persistence property. Several such classes have been studied in the literature; see, for instance,
\cite{MMV,N2} and the references therein.

A particularly interesting class is that of square-free monomial ideals. These ideals have a natural combinatorial
description in terms of families of subsets of $[n]$, and this structure can be used to study the associated primes
of their powers. It is known that every square-free monomial ideal in at most five variables satisfies the (strong) persistence
property \cite{BNT}.
For $n \geq 7$, the existence of square-free monomial ideals that do not satisfy the persistence property (see \cite{MS} for a counterexample in seven variables, \cite{CNQ_2} for a counterexample in ten variables, and \cite{ANKR, Kaiser2014} for counterexamples in twelve variables) allows us to construct counterexamples among square-free monomial ideals in $K[x_1, \ldots, x_n]$ for any $n \geq 7$ using the expansion technique.
 Thus, the next case to consider is the case of six variables. Despite the results available in
lower dimensions, the persistence property for square-free monomial ideals in six variables has remained unresolved.

The central aim of this paper is to settle this case. Our main result is the following.

\begin{theorem}\label{main}
Every square-free monomial ideal in six variables satisfies
the persistence property. In other words, if
$I\subseteq K[x_1,\ldots,x_6]$ is a square-free monomial
ideal, then $\Ass_R(R/I^k)\subseteq\Ass_R(R/I^{k+1})$ for all $k\geq 1.$
\end{theorem}

The proof combines methods from combinatorial commutative algebra
with properties of the integral closures of powers of monomial
ideals. We use a fractional-product characterization of integral
closure and establish a rounding lemma for vectors with entries
in $\{0,1\}$. These tools allow us to reduce the existence of a
hole in an arbitrary power of a square-free monomial ideal in
six variables to the existence of a hole in one of its second,
third, or fourth powers. Here, a hole of $I^t$ means a monomial
in $\overline{I^t}\setminus I^t$.

We then prove that a hole in the fourth power gives rise to a
hole in the second power. Consequently, if some power of $I$
is not integrally closed, then at least one of $I^2$ and $I^3$
is not integrally closed. The next step is to investigate the
consequences of holes in these two powers. More precisely,
Proposition~\ref{prop:square} shows that a hole in $I^2$ forces
the homogeneous maximal ideal $\mathfrak m$ to belong to
$\Ass_R(R/I^s)$ for every $s\geq 2$, while
Proposition~\ref{prop:cube} establishes the same conclusion
for every $s\geq 3$ when $I^3$ has a hole. Finally, these
results, together with the separation argument in
Theorem~\ref{main} for socle monomials outside the integral
closure and the reduction to fewer variables, establish the
desired persistence property.

 The paper is organized as follows. In Section \ref{section 2}, we introduce the notation and preliminary facts concerning monomial ideals, integral closure, and socle monomials. In Section \ref{section 3}, we establish a rounding lemma (Lemma \ref{lem:rounding}) for fractional products of vectors with entries in $\{0,1\}$. Using this lemma, we prove Proposition \ref{prop:reduce}, which shows that the existence of a hole in a power of a square-free monomial ideal in six variables can be reduced to the existence of a hole in the second, third, or fourth power. We also establish Corollary \ref{cor:hole-socle}, which shows that the existence of a hole implies that the homogeneous maximal ideal is associated to the corresponding quotient. In Section \ref{section 4}, we prove that a hole in the fourth power yields a hole in the second power (Lemma \ref{lem:four}). As a consequence, Corollary \ref{cor:normality} provides a criterion for normality in terms of the integral closedness of the second and third powers. In Section \ref{section 5}, we first establish a propagation lemma (Lemma \ref{lem:propagate}) and then prove that a hole in the second power forces the homogeneous maximal ideal to be associated to every subsequent power (Proposition \ref{prop:square}). We also establish a graph-theoretic lemma concerning fractional perfect matchings on six vertices (Lemma \ref{lem:matching}), which is used to prove the analogous result for holes in the third power (Proposition \ref{prop:cube}). Finally, in Section \ref{section 6}, we prove the main theorem (Theorem \ref{main}) by combining the preceding results with a separation argument and a localization argument, thereby establishing the persistence property for all square-free monomial ideals in six variables.

\section{Notation and preliminary facts}  \label{section 2}
Unless otherwise specified, let $R=K[x_1,\ldots,x_n]$, where $K$ is an arbitrary field, and let $\mm=(x_1,\ldots,x_n)$. We use $[n]=\{1,\ldots,n\}$ and $\NN=\{0,1,2,\ldots\}$. For $a=(a_1,\ldots,a_n)\in\NN^n$, write $x^a=x_1^{a_1}\cdots x_n^{a_n}$. All vector inequalities are coordinatewise. For $F\subseteq[n]$, set
\[
 x_F=\prod_{i\in F}x_i,\qquad
 \one_F=(\mathbf{1}_{i\in F})_{i=1}^n,\qquad
 F^c=[n]\setminus F.
\]
Here, $\one_F$ stands for  the incidence vector of $F$, $\one$ denotes the vector of all ones (in the appropriate dimension), and the support of a vector $u$ is $\supp(u)=\{i:u_i\ne0\}$, where \(u_i\) denotes the \(i\)-th coordinate  of the vector \(u\).
 Thus the exponent vector of $x_F$ is $\one_F$.

A monomial ideal $I$ is \emph{square-free} if its unique minimal monomial generating set $G(I)$ consists of square-free monomials. The supports of the members of $G(I)$ form an antichain under inclusion: no two distinct minimal generators divide one another. An ideal has the \emph{persistence property} if $\Ass_R(R/I^t)\subseteq\Ass_R(R/I^{t+1})$ for every $t\geq1$. The zero ideal and the unit ideal have this property and are normal. We therefore assume, whenever we use a list of minimal generators below, that $I$ is nonzero and proper.

For an ideal $J\subseteq R$, an element $f\in R$ is integral over $J$ if there is an equation
\[
 f^d+c_1f^{d-1}+\cdots+c_d=0,\qquad c_j\in J^j,
 \quad d\geq1.
\]
The integral closure $\ic J$ of $J$ is the set of elements integral over $J$. The ideal $J$ is integrally closed if $\ic J=J$, and is \emph{normal} if $\ic{J^s}=J^s$ for all $s\geq1$.

For an ideal $J$ and an element $w\in R$, the colon ideal is $(J:w)=\{f\in R:fw\in J\}$. A prime ideal $\pp$ belongs to $\Ass_R(R/J)$ if and only if $\pp=(J:w)$ for some $w\in R\setminus J$. When $J$ is a monomial ideal, a \emph{socle monomial modulo $J$} is a monomial $w\notin J$ such that $x_iw\in J$ for every $i\in[n]$. Equivalently, $(J:w)=\mm$. Moreover,
\[
 \mm\in\Ass_R(R/J)\quad\Longleftrightarrow\quad
 \text{there is a socle monomial modulo }J.
\]
Indeed, if $\mm=(J:f)$ for some $f\notin J$, choose a monomial term $w$ of $f$ outside $J$. Since $x_if\in J$ and membership in a monomial ideal is termwise, $x_iw\in J$ for each $i$. Conversely, the colon ideal of a socle monomial contains $\mm$ and is proper, hence equals $\mm$.

The reader is referred to \cite{HS, V2}  for the relevant definitions and terminology.  


\section{Rounding a fractional product} \label{section 3}
Write $G(I)=\{g_1,\ldots,g_p\}$ and let $v_j=v(g_j)\in\{0,1\}^n$ be the exponent vector of $g_j$. For $t\geq1$ and $a\in\NN^n$, we have
\begin{align}
 x^a\in I^t
 &\iff \sum_{j=1}^p z_jv_j\leq a,\qquad
       \sum_{j=1}^p z_j=t\quad\text{for some }z_j\in\NN,\label{eq:integer}\\
 x^a\in\ic{I^t}
 &\iff \sum_{j=1}^p\lambda_jv_j\leq a,\qquad
       \sum_{j=1}^p\lambda_j=t\quad\text{for some }\lambda_j\in\RR_{\geq0}.\label{eq:fractional}
\end{align}
The first equivalence follows because $I^t$ is generated by products of $t$ members of $G(I)$, with repetitions allowed. We call the coefficients in \eqref{eq:fractional} a \emph{fractional product of weight $t$} fitting under $a$, and the vector $\sum_j\lambda_jv_j$ its load vector.

For the reverse implication in \eqref{eq:fractional}, the feasible set is a polyhedron defined by rational linear equalities and inequalities, so if it is nonempty, it contains a rational point. To see this directly, introduce nonnegative slack variables to turn the inequalities into equalities. Among the nonnegative solutions of this rational system choose one with the smallest number of positive entries. The columns corresponding to its positive entries are linearly independent: otherwise one could perturb along a nonzero dependence, in a direction that decreases at least one positive entry, until an entry becomes zero while keeping all entries nonnegative. The independent columns give a uniquely determined solution on this support, which is rational by Gaussian elimination. Clearing denominators of the rational coefficients in \eqref{eq:fractional}, we obtain $(x^a)^q\in I^{tq}$ for some $q\geq1$. Thus $x^a$ is integral over $I^t$, by the equation $T^q-(x^a)^q=0$ evaluated at $T=x^a$.

Conversely, suppose $x^a$ is integral over $I^t$. In an equation
\[
 x^{da}+c_1x^{(d-1)a}+\cdots+c_d=0,\qquad c_j\in I^{tj},
\]
the monomial $x^{da}$ must cancel with a monomial term of $c_jx^{(d-j)a}$ for some $j\geq1$. Therefore $x^{ja}$ occurs in $c_j$ and lies in $I^{tj}$. Applying \eqref{eq:integer} and dividing the resulting integer coefficients by $j$ gives \eqref{eq:fractional}.

It will also be useful to express \eqref{eq:fractional} geometrically. Define the Newton polyhedron of $I^t$ by
\[
 P_t=t\conv\{v_1,\ldots,v_p\}+\RR_{\geq0}^n,
\]
where $\conv$ denotes the convex hull. Then $x^a\in\ic{I^t}$ if and only if $a\in P_t$. The set $P_t$ is convex and closed: the convex hull of the finitely many vectors is compact, and its sum with the closed nonnegative orthant is closed. In particular, if $a\notin P_t$, there exists $c\in\RR_{\geq0}^n$ such that
\begin{equation}
 c\cdot a<t\min_j c\cdot v_j.\label{eq:separation}
\end{equation}
For completeness, let $y$ be a point of $P_t$ nearest to $a$ in Euclidean distance and put $c=y-a$. Such a point exists by closedness, since the minimum may be taken on a sufficiently large closed ball. For any $z\in P_t$, the segment from $y$ to $z$ lies in $P_t$, and minimizing the squared distance to $a$ along this segment gives $c\cdot(z-y)\geq0$. Taking $z=y+se_i$ for $s>0$, where $e_i$ is the $i$th standard basis vector, gives $c_i\geq0$. Also $c\cdot a=c\cdot y-\|c\|^2<c\cdot y$. The minimum of $c\cdot z$ on $P_t$ is $t\min_j c\cdot v_j$, which proves \eqref{eq:separation}.

To justify that it is enough to test integral closedness on monomials, suppose that a nonzero polynomial $f$ is integral over $I^t$. For $c\in\RR_{\geq0}^n$, let $\wt_c(f)$ be the minimum of $c\cdot a$ over the exponent vectors $a$ of its monomial terms. Set $\wt_c(0)=+\infty$. The least-weight forms of two nonzero polynomials have nonzero product, since $R$ is a domain. Hence $\wt_c(fh)=\wt_c(f)+\wt_c(h)$ for nonzero $f,h$. Set $d_c=\min_j c\cdot v_j$. Every term of a coefficient $c_j\in I^{tj}$ has weight at least $tj d_c$. If $\wt_c(f)<td_c$, the term $f^d$ in an integral equation for $f$ has strictly smaller least weight than every nonzero term $c_jf^{d-j}$, since
\[
 tj d_c+(d-j)\wt_c(f)>d\wt_c(f)\qquad(j\geq1).
\]
Its least-weight form could not cancel, a contradiction. Thus every exponent of $f$ has $c$-weight at least $td_c$ for every $c\geq0$. By \eqref{eq:separation}, all those exponents lie in $P_t$. By \eqref{eq:fractional}, every monomial term of $f$ is integral over $I^t$. Consequently, if all monomials integral over $I^t$ belong to $I^t$, then every polynomial integral over $I^t$ belongs to $I^t$ as well.

We call a monomial $x^a\in\ic{I^t}\setminus I^t$ a \emph{hole at exponent $t$}. Thus $I^t$ is integrally closed if and only if it has no hole.


\begin{lemma}\label{lem:rounding}
Suppose $u_1,\ldots,u_m\in\{0,1\}^n$, $b\in\NN^n$, and
\[
 0<\lambda_j<1\quad(j\in[m]),\qquad
 \sum_{j=1}^m\lambda_j=r\in\mathbb Z,\qquad
 \sum_{j=1}^m\lambda_ju_j\leq b.
\]
Assume that there is no subset $T\subseteq[m]$ with $|T|=r$ and $\sum_{j\in T}u_j\leq b$ (that is, no rounding to $r$ distinct column indices exists). Then the following hold.
\begin{enumerate}[label=(\roman*)]
\item Both $r$ and $m-r$ are at least two.
\item If $r=2$, then $n\geq6$. If also $n=6$, then $b=\one$, every column has exactly three ones, the supports of any two distinct columns intersect, and $\sum_j\lambda_ju_j=\one$.
\item The complementary data
\[
 \widetilde u_j=\one-u_j,\quad \widetilde\lambda_j=1-\lambda_j,
 \quad \widetilde r=m-r,\quad
 \widetilde b=(m-r)\one-\sum_{j=1}^mu_j+b
\]
satisfy the same hypotheses and conclusions (with the tilded notation).
\end{enumerate}
\end{lemma}

\begin{proof}
Since $0<\lambda_j<1$, we have $1\leq r\leq m-1$. First observe that the complementary coefficients satisfy $0<\widetilde\lambda_j<1$ and have sum $m-r$. Moreover,
\[
 \sum_j\widetilde\lambda_j\widetilde u_j
 =(m-r)\one-\sum_j u_j+\sum_j\lambda_ju_j
 \leq\widetilde b.
\]
In particular, $\widetilde b\in\NN^n$. For every $r$-subset $T\subseteq[m]$,
\[
 \sum_{j\notin T}\widetilde u_j
 =(m-r)\one-\sum_{j=1}^m u_j+\sum_{j\in T}u_j.
\]
It follows that $\sum_{j\in T}u_j\leq b$ if and only if $\sum_{j\notin T}\widetilde u_j\leq\widetilde b$. Thus a rounding exists for the original data exactly when it exists for the complementary data.

If $r=1$, each individual column $u_j$ is at most $b$. In fact, if $(u_j)_i=1$, then $b_i\geq\lambda_j>0$, and the integrality of $b_i$ gives $b_i\geq1$. This contradicts the absence of a rounding. Applying the same argument to the complementary data excludes $m-r=1$. This proves (i) and the assertion about the hypotheses in (iii).

Now let $r=2$. Set
\[
 D=\{i\in[n]:b_i=1\},\qquad D_j=D\cap\supp(u_j),\qquad
 l_i=\sum_{k=1}^m\lambda_k(u_k)_i.
\]
If $b_i=0$, every column is zero in coordinate $i$, since all the coefficients are positive. If $b_i\geq2$, any two columns fit in that coordinate. Thus, since no two distinct columns have sum at most $b$, the sets $D_j$ intersect pairwise. For each $j$ we obtain
\begin{align*}
 |D_j|&\geq\sum_{i\in D_j}l_i
 =\sum_{k=1}^m\lambda_k|D_j\cap D_k|\\
 &\geq\lambda_j|D_j|+\sum_{k\ne j}\lambda_k
 =2+\lambda_j(|D_j|-1).
\end{align*}
Here the first inequality uses $l_i\leq1$ for $i\in D$, and the second uses pairwise intersection. Rearranging gives
$(1-\lambda_j)|D_j|\geq2-\lambda_j>2(1-\lambda_j)$.
Since $1-\lambda_j>0$, we have $|D_j|\geq3$. Consequently,
\[
 n\geq|D|\geq\sum_{i\in D}l_i
 =\sum_j\lambda_j|D_j|\geq3\sum_j\lambda_j=6.
\]
If $n=6$, equality holds throughout. Thus $D=[6]$, so $b=\one$. Also $l_i=1$ for every $i$, and, because every $\lambda_j$ is positive, each $D_j$ has size three. Since $D=[6]$, the $D_j$ are the column supports. This proves (ii), and applying (i) and (ii) to the complementary data completes (iii).
\end{proof}


\begin{proposition}\label{prop:reduce}
Every square-free monomial ideal in at most five variables is normal. In six variables, if $I^t$ has a hole, then $I^r$ has a hole for some $r\leq t$ with $r\in\{2,3,4\}$. If the reduction gives $r=4$, the reduced fractional product has exactly six distinct generator columns, each with a coefficient strictly between zero and one.
\end{proposition}

\begin{proof}
Suppose $x^a$ is a hole at exponent $t$. By \eqref{eq:fractional}, it has a fractional product of weight $t$. We first show that we may choose such a product with at most $n$ positive coefficients. Consider the linear optimization problem
\[
 \text{maximize }\sum_{j=1}^p\gamma_j\quad\text{subject to}\quad
 \gamma_j\geq0,\qquad \sum_{j=1}^p\gamma_jv_j\leq a.
\]
Its feasible set is nonempty and compact: each $v_j$ is nonzero, and summing the coordinate inequalities gives $\sum_j\gamma_j\leq\sum_i a_i$. Choose a maximizer with the smallest possible number of positive coefficients. Its positive columns are linearly independent. Indeed, if there is a nonzero dependence $\sum_j h_jv_j=0$ supported on these columns, then for sufficiently small $\epsilon>0$ the coefficient vectors $\gamma+\epsilon h$ and $\gamma-\epsilon h$ are nonnegative and feasible. If $\sum_jh_j\ne0$, one of them improves the objective, a contradiction. If $\sum_jh_j=0$, move in either feasible direction up to the first point where a positive coefficient becomes zero. The load vector and objective remain unchanged, contradicting minimality of the support. Hence the number of positive coefficients is at most $n$.

Let $M$ be the maximum objective value. The original fractional product gives $M\geq t$. Rescaling the chosen maximizer by $t/M$ yields coefficients $\lambda_j$ of total weight $t$ with at most $n$ positive entries, still fitting under $a$. Subtract their integer parts and set
\[
 b=a-\sum_j\lfloor\lambda_j\rfloor v_j,\qquad
 r=t-\sum_j\lfloor\lambda_j\rfloor,\qquad
 \theta_j=\lambda_j-\lfloor\lambda_j\rfloor.
\]
We have $b\in\NN^n$, $\sum_j\theta_j=r$, and $\sum_j\theta_jv_j\leq b$. If $r=0$, all the $\theta_j$ vanish, and the integer parts already give a product of $t$ generators dividing $x^a$, a contradiction. Thus $r\geq1$. By \eqref{eq:fractional}, $x^b\in\ic{I^r}$. If $x^b\in I^r$, multiplying a product of $r$ generators dividing $x^b$ by $\prod_jg_j^{\lfloor\lambda_j\rfloor}$ gives a product of $t$ generators dividing $x^a$. Hence $x^b\notin I^r$.

Retain only the $m$ columns with $\theta_j>0$. They are distinct generator columns, $m\leq n$, and their coefficients are strictly between zero and one. No $r$ distinct retained columns fit under $b$, because $x^b\notin I^r$. Lemma~\ref{lem:rounding} therefore applies, giving $r\geq2$ and $m-r\geq2$. If $n\leq5$, then $m\leq5$, so at least one of $r$ and $m-r$ equals two. Lemma~\ref{lem:rounding}(ii), applied either to the original reduced data or to their complementary data, forces $n\geq6$, a contradiction. Thus no hole exists in any power of a square-free monomial ideal in at most five variables, which proves normality.

If $n=6$, then $2\leq r\leq m-2\leq4$ and $r\leq t$. When $r=4$ these inequalities force $m=6$, as required.
\end{proof}


\begin{corollary}\label{cor:hole-socle}
If $x^b$ is a hole at exponent $s$ for a square-free monomial ideal $I\subseteq K[x_1,\ldots,x_6]$, then
\[
 1\leq b_i\leq s-1\quad\text{for every }i\in[6],
 \qquad \mm\in\Ass_R(R/I^s).
\]
\end{corollary}

\begin{proof}
Suppose first that $b_i=0$. Every generator having positive weight in a fractional product for $x^b$ must omit $x_i$. Let $J$ be the ideal generated by these generators in the polynomial ring in the remaining five variables. The fractional product gives $x^b\in\ic{J^s}$ in that ring. By Proposition~\ref{prop:reduce}, $J$ is normal, so $x^b\in J^s\subseteq I^s$, a contradiction.

For the upper bound, let $\pi_i$ be the homomorphism setting $x_i=1$ and leaving all other variables unchanged, and let $J$ be the ideal generated by $\pi_i(g)$ for $g\in G(I)$ in the five-variable ring. This is a square-free monomial ideal (possibly the unit ideal). Projecting a fractional product for $x^b$ gives $\pi_i(x^b)\in\ic{J^s}$, by \eqref{eq:fractional} when $J$ is proper, and trivially when $J$ is the unit ideal. Normality gives $\pi_i(x^b)\in J^s$. Thus there are $s$ generators $g_1',\ldots,g_s'$ of $I$ (chosen from $G(I)$, with repetitions allowed) such that
\[
 \pi_i(g_1'\cdots g_s')\mid\pi_i(x^b).
\]
Indeed, the projected generators generate $J$, so products of $s$ of them generate $J^s$; each factor can be lifted to a corresponding original generator. Since the original generators are square-free, the exponent of $x_i$ in the lifted product is at most $s$. Therefore, if $b_i\geq s$, the product divides $x^b$, again a contradiction. This proves both bounds on $b_i$.

The same lifting argument gives $x_i^s x^b\in I^s$ for every $i$. In particular, a multiple $x^{b+c}$ of $x^b$ lying outside $I^s$ must satisfy $0\leq c_i\leq s-1$ for all $i$. There are only finitely many such multiples, and at least one exists, namely $x^b$. Choose a maximal one $w$ under divisibility. Then $w\notin I^s$, and for every $i$ the monomial $x_iw$ belongs to $I^s$ by maximality. Thus $w$ is a socle monomial modulo $I^s$, and $(I^s:w)=\mm$.
\end{proof}


\section{A hole at the fourth power reduces to the square} \label{section 4}
From now on we work in six variables unless indicated otherwise. Write $X=x_1x_2x_3x_4x_5x_6$. For convenience we identify a square-free generator $x_F$ with its support $F$ when discussing intersections and complements.

\begin{lemma}\label{lem:four}
If the reduction in Proposition~\ref{prop:reduce} gives $r=4$, then $X\in\ic{I^2}\setminus I^2$.
\end{lemma}

\begin{proof}
Let $x^b$ be the reduced hole at exponent four. By Proposition~\ref{prop:reduce}, its fractional product uses six distinct columns $u_1,\ldots,u_6$ with coefficients $0<\lambda_j<1$ of sum four. Apply Lemma~\ref{lem:rounding} to the complementary data, for which $\widetilde r=2$. By the equality case in part (ii), all six complementary columns have three ones, their supports intersect pairwise, and their weighted sum is $\widetilde b=\one$. Hence each original column also has three ones. Write $u_j=\one_{F_j}$ and $\eta_j=1-\lambda_j$. Then
\begin{equation}
 \sum_{j=1}^6\eta_j=2,\qquad
 \sum_{j=1}^6\eta_j\one_{F_j}=\one,\qquad
 b=\sum_{j=1}^6\one_{F_j}-\one.
 \label{eq:four}
\end{equation}
The second identity follows from $\sum_j\eta_j(\one-u_j)=\one$ and $\sum_j\eta_j=2$. The last follows from the definition of $\widetilde b$. Any two of the original triples $F_j$ intersect, because two triples on six vertices are disjoint if and only if their complements are disjoint. The fractional product in \eqref{eq:four} shows that $X\in\ic{I^2}$. We must prove that $X\notin I^2$, taking into account all the generators of $I$, not just the six retained generators.

Let $d_i$ be the number of these six triples that contain $i$. If $d_i=3$ for all $i$, then \eqref{eq:four} gives $b=2\one$ and $x^b=X^2$. If $X$ belonged to $I^2$, then $x^b\in I^4$, contrary to the choice of $x^b$.

Assume next that the counts $d_i$ are not all three. Since $\sum_i d_i=6\cdot3=18$, there is a vertex $p$ with $d_p\leq2$. The load of $p$ in \eqref{eq:four} is one and each $\eta_j<1$, so $d_p=2$. The two triples through $p$ together contain at most five vertices; choose $q$ outside their union. No triple contains both $p$ and $q$. Their combined load is two, equal to the total weight:
\[
 \sum_j\eta_j\bigl(\mathbf{1}_{p\in F_j}+\mathbf{1}_{q\in F_j}\bigr)
 =2=\sum_j\eta_j.
\]
Each parenthesized expression is at most one, and all weights are positive. Thus every triple contains exactly one of $p,q$.

Put $W=[6]\setminus\{p,q\}$. The triples through $p$ have the form $\{p\}\cup A$ with $A\subset W$, $|A|=2$; the triples through $q$ have the form $\{q\}\cup B$ with $B\subset W$, $|B|=2$. Define two nonnegative weight functions on the two-element subsets $P$ of $W$ as follows:
\begin{align*}
 \alpha(P)&=\sum_{j:F_j=\{p\}\cup P}\eta_j,\\
 \beta(P)&=\sum_{j:F_j=\{q\}\cup(W\setminus P)}\eta_j.
\end{align*}
An empty sum is zero. Each family has total weight one, by the loads at $p$ and $q$. For every $i\in W$, the total weight of the triples through $p$ that contain $i$, plus the corresponding weight of the triples through $q$, equals one. Since the total weight through $q$ is one, this means
\[
 \sum_{P\ni i}\alpha(P)=\sum_{P\ni i}\beta(P).
\]
The supports of $\alpha$ and $\beta$ are disjoint. Otherwise, for some pair $P$, both $\{p\}\cup P$ and $\{q\}\cup(W\setminus P)$ would be among the original triples, which is impossible because those two triples are disjoint.

Set $\delta(P)=\alpha(P)-\beta(P)$. The preceding load identities give $\sum_{Q\ni i}\delta(Q)=0$ for every $i\in W$. For any pair $P$, summing these equations over $i\in P$ and subtracting their sum over $i\in W\setminus P$ yields that 
\[
 0=\sum_{\substack{Q\subset W\\|Q|=2}}
 \bigl(|Q\cap P|-|Q\cap(W\setminus P)|\bigr)\delta(Q)
 =2\delta(P)-2\delta(W\setminus P).
\]
In the last equality, every pair other than $P$ and its complement has one vertex on each side and contributes zero. Therefore $\delta(P)=\delta(W\setminus P)$. The weights here are real numbers, independent of the characteristic of $K$.

By disjointness of the supports, if $\alpha(P)>0$, then $\delta(P)>0$, which forces $\alpha(W\setminus P)>0$. Likewise, if $\beta(P)>0$, then $\delta(P)<0$, which forces $\beta(W\setminus P)>0$. Each family is nonempty and therefore contains a pair and its complement. We may thus choose two distinct triples through $p$ and two distinct triples through $q$ such that the two triples through each of $p$ and $q$ use every vertex of $W$ exactly once between them. Their product is $X^2$: $p$ and $q$ each appear twice, and every vertex of $W$ appears once in each of the two selected pairs of triples.

Let $g,g'$ be the two remaining generators among the six. Using the last identity in \eqref{eq:four}, we get
\[
 x^b=\frac{\prod_{j=1}^6 x_{F_j}}{X}
     =\frac{X^2gg'}{X}=Xgg'.
\]
If $X\in I^2$, then $x^b\in I^4$, again a contradiction. Therefore $X\in\ic{I^2}\setminus I^2$ in both cases.
\end{proof}


\begin{corollary}\label{cor:normality}
Let $I$ be a square-free monomial ideal in six variables. If $I^t$ has a hole, then $I^r$ has a hole for some $r\in\{2,3\}$ with $r\leq t$. In particular,
\[
 I\text{ is normal}\quad\Longleftrightarrow\quad
 I^2\text{ and }I^3\text{ are integrally closed}.
\]
\end{corollary}
\begin{proof}
By Proposition~\ref{prop:reduce}, a hole reduces to exponent two, three or four. In the last case, Lemma~\ref{lem:four} gives a hole at exponent two. This proves the first assertion. The normality criterion follows since failure of normality is equivalent to the existence of a hole in some power. The converse is immediate from the definition of normality.
\end{proof}


\section{Propagation from the second and third powers} \label{section 5}
We first record two sufficient conditions under which multiplication by a fixed minimal generator preserves nonmembership in ordinary powers. The following lemma holds in any number of variables.

\begin{lemma}\label{lem:propagate}
Let $s\geq1$, $x^b\notin I^s$, with $0\leq b_i\leq s$ for every $i$, and let $g=x_F\in G(I)$. If either
\begin{equation}
 \sum_{i\notin F}b_i\leq s
 \qquad\text{or}\qquad
 \sum_{i\in F}(s-b_i)\leq s,
 \label{eq:tests}
\end{equation}
then $x^bg^k\notin I^{s+k}$ for all $k\geq0$. If $x^b$ is a hole at exponent $s$, then $x^bg^k$ is a hole at exponent $s+k$ for all $k\geq0$.
\end{lemma}

\begin{proof}
Suppose that $x^bg\in I^{s+1}$. Then there are $s+1$ minimal generators $h_1,\ldots,h_{s+1}$, not necessarily distinct, whose product divides $x^bg$.

Assume the first inequality in \eqref{eq:tests}. Every minimal generator other than $g$ contains a variable outside $F$, by the minimality of $G(I)$. The total exponent of variables outside $F$ in $x^bg$ is $\sum_{i\notin F}b_i\leq s$. Therefore at most $s$ of the $s+1$ factors can be different from $g$. Cancelling a factor equal to $g$ yields a product of $s$ generators dividing $x^b$, a contradiction.

Assume instead the second inequality. Enlarge each square-free factor $h_j$ by multiplying it by some of the variables indexed by $F$ that it does not already contain. Do this until the total number of occurrences of each $x_i$ with $i\in F$ among the enlarged factors is exactly $b_i+1$. This is possible independently for each $i\in F$: its original number of occurrences is at most $b_i+1$, and $b_i+1\leq s+1$. Write $h'_1,\ldots,h'_{s+1}$ for the resulting square-free monomials, so that $h_j\mid h'_j$ for all $j$ and $\prod_j h'_j\mid x^bg$. The total number of missing occurrences of variables indexed by $F$ among these factors is
\[
 \sum_{i\in F}\bigl((s+1)-(b_i+1)\bigr)
 =\sum_{i\in F}(s-b_i)\leq s.
\]
If each of the $s+1$ factors missed some variable indexed by $F$, the total number of missing occurrences would be at least $s+1$. Thus at least one factor, say $h'_1$, contains every variable indexed by $F$, so $g\mid h'_1$. Cancelling $g$ gives  that
\[
 (h'_1/g)h'_2\cdots h'_{s+1}\mid x^b,
 \qquad h_2\cdots h_{s+1}\mid x^b.
\]
The second divisibility follows because each original factor divides its enlarged factor. This contradicts $x^b\notin I^s$.

In either case, $x^bg\notin I^{s+1}$. Replace $b$ by $b+\one_F$ and $s$ by $s+1$. The new coordinates are between zero and $s+1$, and the left-hand side of each inequality in \eqref{eq:tests} is unchanged. Induction proves $x^bg^k\notin I^{s+k}$ for every $k\geq0$. Finally, if $x^b\in\ic{I^s}$, adding $k$ to the coefficient of $g$ in a fractional product for $x^b$ gives a fractional product for $x^bg^k$ of weight $s+k$. Hence $x^bg^k\in\ic{I^{s+k}}$, proving the last assertion.
\end{proof}


\begin{proposition}\label{prop:square}
If $I^2$ has a hole, then $\mm\in\Ass_R(R/I^s)$ for every $s\geq2$.
\end{proposition}

\begin{proof}
By Corollary~\ref{cor:hole-socle}, the only possible hole at exponent two is $X$. Thus $X\in\ic{I^2}\setminus I^2$. We distinguish three cases.

\smallskip\noindent\textbf{Case 1. There is a minimal generator of degree different from three.}
If $g=x_F$ has degree at least four, then $\sum_{i\notin F}1=6-|F|\leq2$, so the first inequality of \eqref{eq:tests} holds for $b=\one$, $s=2$. If $g$ has degree at most two, then $\sum_{i\in F}(2-1)=|F|\leq2$, so the second inequality holds. By Lemma~\ref{lem:propagate}, $Xg^k$ is a hole at exponent $k+2$ for every $k\geq0$. Corollary~\ref{cor:hole-socle} gives the required associated prime.

\smallskip\noindent\textbf{Case 2. Every minimal generator has degree three, and $Xg\notin I^3$ for some $g\in G(I)$.}
Let $\FF=\{F\subseteq[6]:x_F\in G(I)\}$ be the family of triples. Its members intersect pairwise, since two disjoint triples would have product $X$, contradicting $X\notin I^2$. Moreover, each of the six vertices occurs in the family: a fractional product for $X$ has total weight two, and since all generators have degree three its total coordinate load is six. Each coordinate load is at most one, so all six loads equal one.

Fix a generator $g=x_F$ satisfying $Xg\notin I^3$. For any $k\geq1$, suppose $Xg^k\in I^{k+2}$. Each factor other than $g$ in a product of $k+2$ generators dividing $Xg^k$ uses at least one variable outside $F$. The total available exponent outside $F$ is three. Thus at most three factors can differ from $g$, and the product must contain at least $k-1$ copies of $g$. Cancelling $k-1$ of them yields a product of three generators dividing $Xg$, a contradiction. So $Xg^k\notin I^{k+2}$ for every $k\geq1$. Adding $k$ copies of $g$ to the original fractional product for $X$ shows that $Xg^k\in\ic{I^{k+2}}$. Hence these monomials are holes, and Corollary~\ref{cor:hole-socle} applies, including at $s=2$.

\smallskip\noindent\textbf{Case 3. Every minimal generator has degree three, and $Xx_F\in I^3$ for every $F\in\FF$.}
As in Case 2, $\FF$ is a pairwise intersecting family of triples and every vertex occurs in some member of $\FF$. We first derive a combinatorial property of this family.

For any $F\in\FF$, a product of three generators dividing $Xx_F$ equals $Xx_F$, because both monomials have degree nine. None of the three factors can equal $x_F$, since otherwise cancelling that factor would give $X\in I^2$. Each of the three factors therefore contains at least one vertex outside $F$. The total exponent outside $F$ in $Xx_F$ is three, and every outside vertex has exponent one. Thus each factor contains exactly one outside vertex, and these outside vertices are distinct. Each factor has size three and hence omits exactly one vertex of $F$. Moreover, each vertex of $F$ occurs twice in $Xx_F$, so each is omitted by exactly one factor. Consequently, for each $F\in\FF$ there exists a bijection
\begin{equation}
 \sigma:F\longrightarrow F^c\quad\text{such that}\quad
 (F\setminus\{i\})\cup\{\sigma(i)\}\in\FF
 \quad\text{for every }i\in F.
 \label{eq:bijection}
\end{equation}

\emph{Claim 1. Every pair of distinct vertices is contained in exactly two members of $\FF$. Moreover, exactly one member of each complementary pair of triples belongs to $\FF$.}

Suppose first that some pair $\{a,b\}$ is not contained in any triple of $\FF$. Because $a$ occurs in the family, choose $F=\{a,c,d\}\in\FF$. In the bijection \eqref{eq:bijection} for this triple, the outside vertex $b$ can only replace $a$: if it replaced $c$ or $d$, the resulting triple would contain both $a$ and $b$. Name the other two outside vertices $e,f$ so that $\sigma(c)=e$ and $\sigma(d)=f$. Thus $\{a,d,e\}$ and $\{a,c,f\}$ both belong to $\FF$. Applying \eqref{eq:bijection} to $\{a,d,e\}$, the outside vertex $b$ must again replace $a$. Hence $\{b,d,e\}\in\FF$. But $\{b,d,e\}$ and $\{a,c,f\}$ are disjoint, a contradiction. This proves that every pair is contained in some triple.

Given a pair contained in a triple of $\FF$, applying \eqref{eq:bijection} to that triple and replacing its third vertex produces a distinct triple containing the same pair. Thus every pair occurs in at least two triples. There are $\binom62=15$ pairs, and every triple contains three pairs. Since the family is intersecting, it contains at most one triple from each of the $\binom63/2=10$ complementary pairs of triples. Counting incidences of pairs and triples gives that 
\[
 30=2\binom62\leq3|\FF|\leq3\cdot10=30.
\]
Equality holds throughout. Therefore every pair occurs in exactly two triples, $|\FF|=10$, and exactly one triple from each complementary pair belongs to $\FF$. This proves Claim 1.

\emph{Claim 2. For every three-element subset $E\subseteq[6]$, one has $Xx_E\in I^3$.}

The case $E\in\FF$ is the assumption of Case 3. If $E\notin\FF$, Claim 1 gives $E^c\in\FF$. Write
\[
 E^c=\{a_1,a_2,a_3\},\qquad E=\{b_1,b_2,b_3\},
\]
labelling the vertices so that the bijection in \eqref{eq:bijection} for $E^c$ maps $a_i$ to $b_i$. In particular, $(E^c\setminus\{a_i\})\cup\{b_i\}\in\FF$. The pair $E^c\setminus\{a_i\}$ occurs in exactly two triples, namely $E^c$ and this replacement triple. Hence, for $i\ne j$,
\[
 (E^c\setminus\{a_i\})\cup\{b_j\}\notin\FF.
\]
By Claim 1, its complement must belong to $\FF$. Equivalently,
\[
 (E\setminus\{b_j\})\cup\{a_i\}\in\FF\qquad(i\ne j).
\]
In particular the triples
\[
 H_1=(E\setminus\{b_1\})\cup\{a_2\},\quad
 H_2=(E\setminus\{b_2\})\cup\{a_3\},\quad
 H_3=(E\setminus\{b_3\})\cup\{a_1\}
\]
all belong to $\FF$. Each vertex of $E$ occurs twice in their product, and each vertex of $E^c$ occurs once. Thus $x_{H_1}x_{H_2}x_{H_3}=Xx_E\in I^3$. This proves Claim 2.

\emph{Claim 3. For distinct vertices $i,j$, the monomial $w=Xx_ix_j$ is a socle monomial modulo $I^3$.}

Since all minimal generators have degree three and $\deg(w)=8<9$, we have $w\notin I^3$. If $k\notin\{i,j\}$, then $x_kw=Xx_{\{i,j,k\}}\in I^3$ by Claim 2. To check multiplication by $x_i$, consider the simple graph on $[6]\setminus\{i\}$ whose edges are pairs $\{u,v\}$ such that $\{i,u,v\}\in\FF$. (A simple graph has no loops or multiple edges.) By Claim 1, each vertex $u$ of this graph has degree two, because the pair $\{i,u\}$ occurs in exactly two triples. Every connected component of a finite simple graph with all degrees two is a cycle of length at least three. This follows by tracing edges until a vertex is repeated; no other vertex can attach to the resulting cycle, since its vertices already have degree two. Since our graph has five vertices, it is a single five-cycle.

List the vertices of this cycle in cyclic order as $j,a,b,c,d$. The edges $\{j,a\}$, $\{d,j\}$ and $\{b,c\}$ yield the three triples $\{i,j,a\}$, $\{i,d,j\}$ and $\{i,b,c\}$ in $\FF$. Their product is
\[
 x_{\{i,j,a\}}x_{\{i,d,j\}}x_{\{i,b,c\}}
 =x_i^3x_j^2x_ax_bx_cx_d=Xx_i^2x_j=x_iw.
\]
Thus $x_iw\in I^3$. Interchanging $i$ and $j$ proves $x_jw\in I^3$. Claim 3 follows.

Now fix any $g\in G(I)$. For every $k\geq0$, we have
\[
 \deg(wg^k)=8+3k=3(3+k)-1,
\]
whereas $I^{3+k}$ is generated in degree $3(3+k)$. Hence $wg^k\notin I^{3+k}$. On the other hand, for each $\ell\in[6]$,
\[
 x_\ell wg^k=(x_\ell w)g^k\in I^3I^k=I^{3+k},
\]
where $I^0=R$. Therefore $wg^k$ is a socle monomial modulo $I^{3+k}$ and $\mm$ is associated at every exponent at least three. At exponent two, $\mm$ is associated by Corollary~\ref{cor:hole-socle}. This completes Case 3 and the proof.
\end{proof}


We next give the graph-theoretic fact needed for the third power. For a simple graph on a finite vertex set, a \emph{perfect matching} is a set of edges such that every vertex belongs to exactly one selected edge. A \emph{fractional perfect matching} is an assignment of nonnegative real weights to the edges such that the sum of the weights of the edges incident to each vertex is one.

\begin{lemma}\label{lem:matching}
If a simple graph on six vertices has a fractional perfect matching but no perfect matching, then it consists of two disjoint triangles.
\end{lemma}
\begin{proof}
Let $G$ be the graph and let $A$ be its vertex-edge incidence matrix.
Choose a fractional perfect matching $\lambda$ of $G$ with minimum
support, and set
\[
S=\{e\in E(G):\lambda_e>0\}, \qquad H=(V(G),S).
\]
We first show that the columns of $A$ indexed by $S$ are linearly
independent over $\mathbb R$. Otherwise, there is a nonzero vector
$z\in\mathbb R^{E(G)}$ supported on $S$ such that $Az=0$. Replacing
$z$ by $-z$ if necessary, assume that $z_e>0$ for some $e\in S$.
Set
\[
\varepsilon=\min_{e:\,z_e>0}\frac{\lambda_e}{z_e}.
\]
Then $\lambda-\varepsilon z\geq 0$ and
$A(\lambda-\varepsilon z)=\mathbf 1$. At least one positive entry of
$\lambda$ becomes zero, contrary to the choice of $\lambda$.

Since $A\lambda=\mathbf 1$, every vertex of $H$ has positive degree.
If $v$ has degree one in $H$ and $e=vw$ is its unique incident edge,
then $\lambda_e=1$. The equation at $w$ then gives
$\deg_H(w)=1$. Thus every component of $H$ containing a vertex of
degree one is a single edge.

Let $C$ be any other component of $H$. Its incidence columns are
linearly independent and vanish outside the rows indexed by $V(C)$,
so $|E(C)|\leq |V(C)|$. Since $\deg_C(v)\geq 2$ for every $v\in V(C)$,
\[
2|V(C)|
\leq \sum_{v\in V(C)}\deg_C(v)
=2|E(C)|
\leq 2|V(C)|.
\]
Hence every vertex of $C$ has degree two, and $C$ is a cycle.
An even cycle gives a nonzero linear dependence among its incidence
columns by assigning alternating coefficients $1$ and $-1$ to its
edges. Therefore $C$ is an odd cycle.

If $H$ had no odd cycle, its edge components would form a perfect
matching of $G$. Thus $H$ has at least one odd cycle. Since $H$ has
six vertices and each edge component has two vertices, the number
of odd cycles is even. Each odd cycle has at least three vertices,
so $H$ consists of two triangles, say on vertex sets $T_1$ and $T_2$.

If $G$ contained an edge $uv$ with $u\in T_1$ and $v\in T_2$, then
$uv$, together with the edges on $T_1\setminus\{u\}$ and
$T_2\setminus\{v\}$, would form a perfect matching of $G$.
Hence there is no edge between $T_1$ and $T_2$. As $G$ is simple
and contains both triangles, $G=H$. This finishes the proof. 
\end{proof}

\begin{proposition}\label{prop:cube}
If $I^3$ has a hole, then $\mm\in\Ass_R(R/I^s)$ for every $s\geq3$.
\end{proposition}
\begin{proof}
Let $x^b$ be a hole at exponent three. By Corollary~\ref{cor:hole-socle}, every coordinate of $b$ equals one or two. Set
\[
 U=\{i:b_i=1\},\qquad V=\{i:b_i=2\},\qquad
 u=|U|,\quad v=|V|=6-u.
\]
If either inequality in \eqref{eq:tests} holds for some generator at $s=3$, Lemma~\ref{lem:propagate} produces holes at every exponent at least three and Corollary~\ref{cor:hole-socle} gives the conclusion. We may therefore assume that for every $F\in\FF=\{F\subseteq[6]:x_F\in G(I)\}$ both inequalities fail. Since the sums are integers, this means
\begin{equation}
 C(F):=\sum_{i\in F}(3-b_i)\geq4,\qquad
 D(F):=\sum_{i\notin F}b_i\geq4.
 \label{eq:CD}
\end{equation}
Take a fractional product for $x^b$ with weights $\lambda_F\geq0$ indexed by $F\in\FF$, of total weight three. Put $l_i=\sum_{F\ni i}\lambda_F$. By \eqref{eq:fractional}, $l_i\leq b_i$ for each $i$. Using \eqref{eq:CD}, we obtain
\[
 12=4\sum_F\lambda_F\leq\sum_F\lambda_F C(F)
 =\sum_{i=1}^6(3-b_i)l_i\leq\sum_{i=1}^6(3-b_i)b_i=12.
\]
The final equality holds because $(3-b_i)b_i=2$ for $b_i\in\{1,2\}$. Equality holds everywhere. Since $3-b_i>0$, this implies $l_i=b_i$ for each $i$. Also $C(F)=4$ whenever $\lambda_F>0$, because every $C(F)\geq4$. Similarly,
\[
 \sum_F\lambda_F D(F)=\sum_{i=1}^6 b_i(3-l_i)
 =\sum_{i=1}^6b_i(3-b_i)=12.
\]
Since $D(F)\geq4$ and $\sum_F\lambda_F=3$, we have $D(F)=4$ whenever $\lambda_F>0$.

For a support $F$ with $\lambda_F>0$, put $p=|F\cap U|$ and $q=|V\setminus F|$. The equations $C(F)=D(F)=4$ read
\[
 2p+v-q=4,\qquad u-p+2q=4.
\]
Solving them and using $u+v=6$ gives that 
\[
 p=\frac{12-u-2v}{3}=\frac{u}{3},\qquad
 q=\frac{12-2u-v}{3}=\frac{v}{3}.
\]
Since at least one $\lambda_F$ is positive, $u$ and $v$ are both divisible by three. There are exactly three possibilities.

\smallskip\noindent\textbf{Case 1. $u=v=3$.}
For every $F$ of positive weight, $p=q=1$. Thus $F$ contains precisely one vertex $a\in U$ and precisely two vertices of $V$, omitting a unique vertex $b'\in V$. Associate to $F$ the edge $\{a,b'\}$ of a bipartite graph with vertex classes $U,V$. A bipartite graph has all its edges between its two classes. Distinct such supports correspond to distinct edges. Assign to this edge the weight $\lambda_F$ and use only positive-weight supports to define the graph. At each $a\in U$, the incident weight is $l_a=b_a=1$. At each $b'\in V$, the incident weight is the total weight of the generators omitting $b'$, namely $3-l_{b'}=3-2=1$. Thus the graph has a fractional perfect matching. Since a bipartite graph has no triangle, Lemma~\ref{lem:matching} implies that it has a perfect matching. The three corresponding generators use each vertex of $U$ exactly once, and omit each vertex of $V$ exactly once, hence use each vertex of $V$ exactly twice. Their product is $x^b$, a contradiction to $x^b\notin I^3$. Therefore this case cannot occur under \eqref{eq:CD}.

\smallskip\noindent\textbf{Case 2. $u=6$ and $v=0$.}
Here $b=\one$ and $x^b=X$. For every minimal generator $x_F$, the inequalities in \eqref{eq:CD} give $2|F|\geq4$ and $6-|F|\geq4$. Thus $|F|=2$ for every $F\in\FF$, including those with zero weight. View $\FF$ as the edge set of a simple graph on six vertices. The weights $\lambda_F$ give a fractional perfect matching, since $l_i=1$ at every vertex. An ordinary perfect matching would give a product of three generators equal to $X$, contradicting $X\notin I^3$. By Lemma~\ref{lem:matching}, the graph consists of two disjoint triangles.

Choose any $g\in G(I)$ and let $k\geq0$. If $Xg^k\in I^{3+k}$, then, because all generators have degree two and $\deg(Xg^k)=2(3+k)$, the monomial $Xg^k$ must equal a product of $3+k$ edge monomials. In any product of these edge monomials, the sum of the exponents on the vertices of either triangle is even, since every edge lies wholly in one of the triangles and contributes either zero or two to that sum. But for $Xg^k$, the sum is either $3$ or $3+2k$ on each triangle, and hence is odd. This is impossible. Therefore $Xg^k\notin I^{3+k}$ for every $k\geq0$.

\smallskip\noindent\textbf{Case 3. $u=0$ and $v=6$.}
Here $b=2\one$ and $x^b=X^2$. For every minimal generator $x_F$, \eqref{eq:CD} gives $|F|\geq4$ and $2(6-|F|)\geq4$, hence $|F|=4$. Consider the simple graph on six vertices whose edges are the pairs $F^c$, $F\in\FF$. Give $F^c$ weight $\lambda_F$. Since $l_i=2$ for each $i$, the sum of the weights of edges incident to vertex $i$ is $3-l_i=1$. Thus the graph has a fractional perfect matching. A perfect matching consisting of $F_1^c,F_2^c,F_3^c$ would imply
\[
 \one_{F_1}+\one_{F_2}+\one_{F_3}
 =3\one-\bigl(\one_{F_1^c}+\one_{F_2^c}+\one_{F_3^c}\bigr)
 =2\one,
\]
so that $X^2\in I^3$, a contradiction. Lemma~\ref{lem:matching} implies that the complementary graph consists of two disjoint triangles.

Fix a generator $g=x_F$ and let $k\geq0$. If $X^2g^k\in I^{3+k}$, the equality of degrees $\deg(X^2g^k)=4(3+k)$ forces equality with a product of $3+k$ generators, say $x_{F_1},\ldots,x_{F_{3+k}}$. Taking exponent vectors yields that 
\[
 \sum_{j=1}^{3+k}\one_{F_j}=2\one+k\one_F.
\]
Subtracting this equality from $(3+k)\one$ gives that 
\[
 \sum_{j=1}^{3+k}\one_{F_j^c}=\one+k\one_{F^c}.
\]
The left-hand side is a sum of incidence vectors of edges of the complementary graph. Its coordinate sum on either triangle must be even. The coordinate sum on either triangle on the right is $3$ or $3+2k$, which is odd. This contradiction proves $X^2g^k\notin I^{3+k}$ for all $k\geq0$.

In Cases 2 and 3, adding $k$ copies of $g$ to the original fractional product for $x^b$ gives $x^bg^k\in\ic{I^{3+k}}$. Thus each of these monomials is a hole at exponent $3+k$. Corollary~\ref{cor:hole-socle} now gives $\mm\in\Ass_R(R/I^{3+k})$ for all $k\geq0$, completing the proof.
\end{proof}


\section{Proof of Theorem \ref{main}}  \label{section 6}
We first record two facts about socle monomials and associated primes that apply in any number of variables.

\medskip\noindent\textit{Socle monomials outside the integral closure.}
Suppose $I$ is a nonzero proper square-free monomial ideal in $K[x_1,\ldots,x_n]$ and $w=x^a$ is a socle monomial modulo $I^t$ such that $w\notin\ic{I^t}$. Then $a\notin P_t$, and by \eqref{eq:separation} there exists $c\in\RR_{\geq0}^n$ with
\[
 c\cdot a<td,\qquad d=\min_{1\leq j\leq p}c\cdot v_j.
\]
Choose $g\in G(I)$ such that $c\cdot v(g)=d$. For every $k\geq0$,
\[
 c\cdot(a+kv(g))=c\cdot a+kd<(t+k)d.
\]
Every vector in $P_{t+k}$ has $c$-weight at least $(t+k)d$, since $c\geq0$. Thus $wg^k\notin\ic{I^{t+k}}$, and in particular $wg^k\notin I^{t+k}$. Since $x_iw\in I^t$ for all $i$, we also have
\[
 x_iwg^k\in I^tI^k=I^{t+k}\qquad(i\in[n]).
\]
Consequently, $wg^k$ is a socle monomial modulo $I^{t+k}$ for every $k\geq0$. This proves persistence of the homogeneous maximal ideal whenever such a socle witness exists.

\medskip\noindent\textit{Associated primes of monomial ideals.}
Recall that every associated prime of a monomial ideal is generated by a subset of the variables. We give a short justification. For a proper monomial ideal $J$, choose a monomial $u\notin J$ such that $(J:u)$ is maximal by inclusion among the colon ideals with monomial witnesses outside $J$. Such a maximal colon exists by the ascending chain condition on ideals. Put $Q=(J:u)$, which is a proper monomial ideal. If monomials $a,b$ satisfy $ab\in Q$ and $a\notin Q$, then $ua\notin J$ and
\[
 Q\subseteq(J:ua),\qquad b\in(J:ua).
\]
Maximality gives $(J:ua)=Q$, so $b\in Q$. It follows, by factoring monomials into variables, that every monomial in $Q$ is divisible by a variable belonging to $Q$. Therefore $Q$ is generated by variables and is prime.

Set $J_1=J+(u)$. The quotient $J_1/J$ is isomorphic to $R/Q$ by multiplication by $u$. Repeating the construction yields a strictly ascending chain of monomial ideals from $J$ to $R$, which terminates by Noetherianity. This gives a filtration of $R/J$ whose successive quotients are of the form $R/Q'$ for primes $Q'$ generated by variables. For an exact sequence $0\to A\to B\to C\to0$, one has $\Ass(B)\subseteq\Ass(A)\cup\Ass(C)$: a cyclic submodule of $B$ isomorphic to $R/\pp$ either intersects $A$ nontrivially, giving an element of $A$ with annihilator $\pp$, or embeds in $C$. Here any nonzero element of $R/\pp$ has annihilator $\pp$. Applying this inclusion along the filtration proves the assertion.

\begin{proof}[Proof of Theorem \ref{main}]
Let $R=K[x_1,\ldots,x_6]$. If $I=0$, then $\Ass_R(R/I^t)=\{(0)\}$ for every $t\geq1$ because $R$ is a domain. If $I=R$, then $R/I^t=0$ and the associated prime set is empty. Thus assume that $I$ is nonzero and proper.

First suppose that $\mm\in\Ass_R(R/I^t)$. By the preliminary facts there is a socle monomial $w$ modulo $I^t$. If $w\notin\ic{I^t}$, the separation argument above shows that $\mm\in\Ass_R(R/I^{t+k})$ for all $k\geq0$. Otherwise, $w\in\ic{I^t}\setminus I^t$ is a hole. Corollary~\ref{cor:normality} gives a hole at some exponent $r\in\{2,3\}$ with $r\leq t$. Proposition~\ref{prop:square} if $r=2$, or Proposition~\ref{prop:cube} if $r=3$, gives $\mm\in\Ass_R(R/I^s)$ for every $s\geq r$. In particular, $\mm\in\Ass_R(R/I^{t+1})$.

It remains to consider an associated prime $\pp\ne\mm$ of $R/I^t$. By the monomial-prime fact above, write $\pp=(x_i:i\in A)$ for some proper subset $A\subsetneq[6]$. Let
\[
 K'=K(x_j:j\notin A),\qquad R'=K'[x_i:i\in A],\qquad J=IR'.
\]
More precisely, $R'=S^{-1}R$ for the multiplicative set $S=K[x_j:j\notin A]\setminus\{0\}$. Every variable outside $A$ becomes a unit. Hence $J$ is generated by the square-free monomials obtained from the members of $G(I)$ by deleting the variables outside $A$ (equivalently, setting them equal to one). Also $I^sR'=J^s$, and $\pp R'=(x_i:i\in A)$ is the homogeneous maximal ideal of $R'$.

For every $s\geq1$, we have
\begin{equation}
 \pp\in\Ass_R(R/I^s)
 \quad\Longleftrightarrow\quad
 \pp R'\in\Ass_{R'}(R'/J^s).
 \label{eq:localization}
\end{equation}
Here is a direct verification. If $\pp=(I^s:f)$ for some $f\notin I^s$, then $f/1$ is nonzero modulo $J^s$ since $S\cap\pp=\varnothing$. Moreover, its annihilator in $R'$ is $\pp R'$: if $(h/a)(f/1)$ vanishes modulo $J^s$, then $bhf\in I^s$ for some $b\in S$, so $bh\in\pp$ and hence $h\in\pp$ by primality. Conversely, if $\pp R'$ is associated, choose a socle monomial $w$ in the variables indexed by $A$ modulo $J^s$. For each $i\in A$, $x_iw\in J^s$. Since $J^s$ is generated by the projected products of $s$ original generators, there is a product of $s$ original generators whose projection divides $x_iw$. Multiplying $x_iw$ by a sufficiently large monomial in the variables outside $A$ makes it divisible by this original product. Taking a common multiple of these finitely many monomials gives a monomial $h$ in the outside variables with $x_i hw\in I^s$ for all $i\in A$ (take $h=1$ if $A$ is empty). Because $w\notin J^s$, no monomial involving only variables outside $A$ can multiply $hw$ into $I^s$: after projection it would imply $w\in J^s$. In particular, $hw\notin I^s$. The colon $(I^s:hw)$ is a monomial ideal containing all $x_i$ for $i\in A$ and containing no monomial using only variables outside $A$. Thus $(I^s:hw)=\pp$, proving \eqref{eq:localization}.

Now $|A|\leq5$. Since $\pp R'$ is associated at exponent $t$, $J\ne R'$; also $J\ne0$ since $I\ne0$ and localization of the domain $R$ is injective. In particular $A$ is nonempty. Proposition~\ref{prop:reduce} shows that $J$ is normal over the field $K'$. Thus any socle monomial modulo $J^t$ lies outside $\ic{J^t}=J^t$. Applying the separation argument in $R'$ gives that   $\pp R'\in\Ass_{R'}(R'/J^{t+1}).$ It follows now from  \eqref{eq:localization} that  $\pp\in\Ass_R(R/I^{t+1})$. Together with the maximal ideal case, this proves Theorem  \ref{main}.
\end{proof}


 \bigskip

\noindent\textbf{Funding Declaration}\\
The third author is supported by the Scientific and Technological Research Council of Turkey
(T\"UB\.{I}TAK) under Grant No.~124F113 and is grateful to T\"UB\.{I}TAK for its support.

 \bigskip
\noindent\textbf{Data availability statement}\\
Data sharing is not applicable to this article as no datasets were generated or analysed during the current study.

\bigskip
\noindent\textbf{Disclosure statement}\\
The authors declare no financial or non-financial competing interests.  

\bigskip
\noindent\textbf{AI Declaration}\\
The authors declare that generative artificial intelligence (GAI) tools were used to assist with language editing, proofreading, and improving the grammar and readability of the manuscript, as well as to review and check the mathematical proofs. The use of GAI tools was limited to providing assistance in examining the arguments and verifying the steps of the proofs. The authors take full responsibility for the mathematical results, the correctness of the proofs, and the entire content of the manuscript. 

\bigskip
\noindent\textbf{ORCID}

Mircea Cimpoea\c{s}:~~0000-0002-7774-9883\\
Mehrdad Nasernejad:~~0000-0003-1073-1934\\
Ayesha Asloob Qureshi:~~0000-0002-3400-2069\\
Jonathan T. Toledo:~~0000-0003-3274-1367



\end{document}